\documentclass[11pt,a4paper]{article}
\usepackage[T1]{fontenc}
\usepackage[margin=24mm,top=24mm,bottom=24mm,headheight=15pt,headsep=7mm]{geometry}
\usepackage{amsmath,amsthm}
\usepackage{amssymb}
\usepackage{lmodern}
\usepackage{microtype,booktabs,enumitem,graphicx}
\usepackage{tikz}
\usepackage{fancyhdr,caption,needspace}
\usepackage[bookmarksnumbered,hypertexnames=false]{hyperref}
\definecolor{ink}{HTML}{17374C}
\definecolor{teal}{HTML}{006B65}
\hypersetup{colorlinks=true,linkcolor=ink,citecolor=teal,urlcolor=teal,
 pdftitle={A Linear Bound for Prescribed Edges in Matching Covered Graphs},
 pdfsubject={Prescribed edges in matching covered graphs},
 pdfauthor={Yaxian Zhang and Fuliang Lu}}
\setlist{topsep=4pt,itemsep=2pt,parsep=0pt,leftmargin=1.9em}
\newtheorem{theorem}{Theorem}[section]
\newtheorem{conjecture}[theorem]{Conjecture}
\newtheorem{lemma}[theorem]{Lemma}
\newtheorem{corollary}[theorem]{Corollary}
\newtheorem{proposition}[theorem]{Proposition}
\newcommand{\ep}{\varepsilon}
\newcommand{\dd}{\delta}
\newcommand{\PP}{\mathcal P}
\newcommand{\decompTree}{H_{\mathrm{dec}}}
\newcommand{\pos}[1]{(#1)_+}
\newcommand{\smallhead}[1]{\par\addvspace{5pt}\noindent\textbf{#1.}\enspace}
\tikzset{edge/.style={draw=ink,line width=.87pt,line join=round,line cap=round},
 pt/.style={circle,fill=ink,inner sep=1.6pt},openpt/.style={circle,draw=ink,fill=white,inner sep=1.8pt,line width=.8pt},
 markedge/.style={draw=teal,line width=2.2pt,line cap=round},
 boundary/.style={gray,dashed,line width=.55pt}}
\title{A linear bound for prescribed edges\\[4pt]
in matching covered graphs}
\author{Yaxian Zhang\textsuperscript{1} and Fuliang Lu\textsuperscript{2,}\thanks{%
  Corresponding author.\newline
  E-mails:\ \href{mailto:yaxianzhang@sicnu.edu.cn}{yaxianzhang@sicnu.edu.cn} (Y.~Zhang),
  \href{mailto:flianglu@163.com}{flianglu@163.com} (F.~Lu).}}
\date{\textsuperscript{1}\,School of Mathematical Sciences, Sichuan Normal University,
  Chengdu, 610068, China\\[2pt]
  \textsuperscript{2}\,School of Mathematics and Statistics \& Fujian Key Laboratory of
  Granular Computing and Applications,\\
  Minnan Normal University, Zhangzhou, 363000, China}
\makeatletter
\renewcommand{\@maketitle}{%
  \begin{center}
  {\LARGE\bfseries \@title\par}
  \vspace{7pt}
  {\large \@author\par}
  \vspace{4pt}
  {\small \@date\par}
  \vspace{4pt}
  \end{center}}
\makeatother
\begin{document}
\maketitle
\begin{abstract}
\noindent In 1983, Lov\'asz conjectured that any $k$ prescribed edges of a
matching covered graph lie in a conformal matching covered subgraph
whose cyclomatic number is bounded in terms of $k$ alone.
We prove this conjecture and show that the optimal bound grows
linearly with $k$. More precisely, the least such bound $g^*(k)$
satisfies $1+8(k-2)\le g^*(k)\le 1+74(k-2)$ for~$k\ge2$.
For $k\ge3$, the lower bound holds even for simple planar bricks
of maximum degree at most five. For three prescribed edges, our
examples and a result of de Carvalho and Little give $g^*(3)=9$.
For bipartite graphs, we prove the sharp bound $k-1$.
\end{abstract}

\section{Introduction}\label{sec:intro}

\noindent Little~\cite{Little} proved that any two distinct edges of a matching
covered graph lie on a common conformal even cycle. Three edges
at one vertex cannot lie on a cycle. How many independent cycles
suffice for $k$ prescribed edges?

Graphs are finite and loopless, with parallel edges allowed. A
connected graph with an edge is \emph{matching covered} if every
edge lies in a perfect matching. A subgraph $H$ of $G$ is
\emph{conformal} (or \emph{nice}) if $G-V(H)$ has a perfect
matching, possibly empty. For connected $H$ its \emph{cyclomatic
number} is $c(H)=|E(H)|-|V(H)|+1$.

\begin{conjecture}[Lov\'asz, 1983, {\cite{Lovasz}}]\label{conj:lovasz}
There is a function $g(k)$ such that for every matching covered
graph $G$ and all $e_1,\ldots,e_k\in E(G)$, there is a conformal
matching covered subgraph $H$ of $G$ containing $e_1,\ldots,e_k$
with $c(H)\le g(k)$.
\end{conjecture}

Let $g^*(k)$ be the supremum, over all such $G$ and choices of
edges, of the least possible $c(H)$.

For $k\ge3$, de Carvalho and Little~\cite{CL09,CL14} proved that
any $k$ distinct edges lie in a conformal matching covered subgraph
that is the union of at most $k-1$ cycles, all alternating with
respect to one perfect matching $M$ of $G$. On each cycle the
edges in $M$ alternate with those outside $M$.
Yet even two such cycles can have a union of arbitrarily large
cyclomatic number. Double alternate edges of a $2r$-cycle, $r\ge2$.
Use different copies in the two cycles. Both alternate with respect
to the undoubled edges, but their union has cyclomatic number $r+1$.

We prove Conjecture~\ref{conj:lovasz} and show that $g^*(k)$ grows
linearly. A graph is \emph{bicritical} if deleting any two distinct
vertices leaves a perfect matching. A \emph{brick} is a $3$-connected
bicritical graph~\cite{LM}.

\begin{theorem}\label{thm:main}
For every integer $k\ge2$,
\[
                 1+8(k-2)\ \le\ g^*(k)\ \le\ 1+74(k-2).
\]
The lower bound holds even for simple planar bricks of maximum degree at
most five when $k\ge3$.
\end{theorem}

We may discard repetitions, since the bound increases with $k$.
Henceforth $k$ counts distinct edges. A single edge gives $g^*(1)=0$.
Little's theorem gives $g^*(2)\le1$.
For two parallel edges take the two-cycle they form. For nonparallel
edges apply the theorem to the underlying simple graph and choose the
prescribed copies when lifting the cycle. An even cycle gives equality.

For three distinct edges, de Carvalho and Little~\cite{CL14} proved
that some conformal subgraph $H$ containing them is an even cycle or
is obtained from a connected cubic matching covered multigraph on
$n\le16$ vertices by replacing each edge with a path of odd length.
Such a replacement preserves matching coverage. A perfect matching
using the edge extends along the odd positions of the path, and one
avoiding it extends along the even positions. Both choices exist,
since a compulsory edge in a matching covered graph must have both
ends of degree one. The cubic graph has $3n/2$ edges, and subdivision
preserves the cyclomatic number. Thus $c(H)\le1+n/2\le9$ in the
cubic case. Together with our lower bound this gives $g^*(3)=9$.

Lov\'asz~\cite{Lovasz} noted that the bipartite case follows
from his work with Plummer~\cite{LP}. We give a proof of the sharp
bipartite bound $k-1$ in Corollary~\ref{cor:bip}.

\Needspace{5\baselineskip}
Call the prescribed edges \emph{marks} and let $S$ be their set.
A matching covered graph $H$ containing $S$ is \emph{minimal for $S$}
if no proper conformal matching covered subgraph of $H$ contains $S$.
Conformality is transitive, since the two outside matchings can be
combined. Hence it suffices to bound $c(H)$ for graphs minimal for
$S$. Each such graph also gives a lower bound by taking $G=H$.
When the minimal graph itself is a near-bipartite brick, a result on
removable edges gives the smaller bound $k+3$
(Corollary~\ref{cor:near}).

\smallhead{Outline of the proof}
For the lower bound we construct a graph in which each mark lies
in a unique perfect matching. These matchings cover every edge.
For the upper bound we first reduce to graphs without even two-edge
cuts. We then split $H$ at separating cuts. The perfect matchings
that cross each chosen cut once span a polytope of dimension
$D=c(H)-b\le k-1$, where $b$ counts the nonbipartite pieces
(Lemma~\ref{lem:dimension}). Edmonds, Lov\'asz and Pulleyblank~\cite{ELP}
proved a similar formula for the full perfect matching polytope.

To bound $b$, we set aside branches with no internal mark
(Section~\ref{sec:tree}). The remaining tree may contain long chains
of copies of $K_4$ that add to $b$ without increasing $D$. We bound
these chains by local changes of a matching (Sections~\ref{sec:tracks}
and~\ref{sec:forest}) and the omitted branches by their top degrees
(Section~\ref{sec:branches}). Section~\ref{sec:finish} combines the bounds.

\section{A planar lower bound}\label{sec:lower}

\noindent An edge $a$ \emph{forces} an edge $f$ if every perfect matching through $a$
contains $f$. An edge is \emph{solitary} if it belongs to just one
perfect matching.

\begin{lemma}\label{lem:forced}
If each edge of a matching covered graph $H$ is forced by some member of
a nonempty set $S$, then $H$ is minimal for $S$.
\end{lemma}
\begin{proof}
Let $H'$ be a conformal matching covered subgraph containing $S$. For each
mark extend a perfect matching of $H'$ containing it by the same perfect
matching $N$ of $H-V(H')$. Every edge of $H$ lies in this union of
extensions, hence in $E(H')\cup N$. Connectedness gives $N=\varnothing$
and $H'=H$.
\end{proof}

\begin{proposition}\label{prop:lower}
For every $k\ge3$ there is a simple planar brick $H$ with $14k-26$
vertices and $22k-42$ edges, minimal for a set of $k$ solitary edges.
It can be chosen to have maximum degree at most five.
\end{proposition}

\subsection{The construction}
\noindent Take a plane tree $G_0$ with $k$ leaves in which every nonleaf has degree
three. Call its $k-2$ nonleaves \emph{hubs}. They induce a tree with $k-3$
edges. Follow the boundary of a small regular neighbourhood of $G_0$.
Place a vertex $U_i$ at the tip of leaf $i$, and one vertex $C$ on
\emph{each} side of every edge between hubs. Join successive vertices
in this order to form a perimeter cycle of length $3k-6$.

Keep the hubs and discard all the tree edges. Join each $U_i$ to its
hub. For each $C$ associated with an edge $xy$ between hubs, add a
vertex $D$ adjacent to $C,x,y$. Call the resulting graph $G_1$.
We call a perimeter edge a \emph{corner} at the hub where the
boundary passes from one branch to the next.

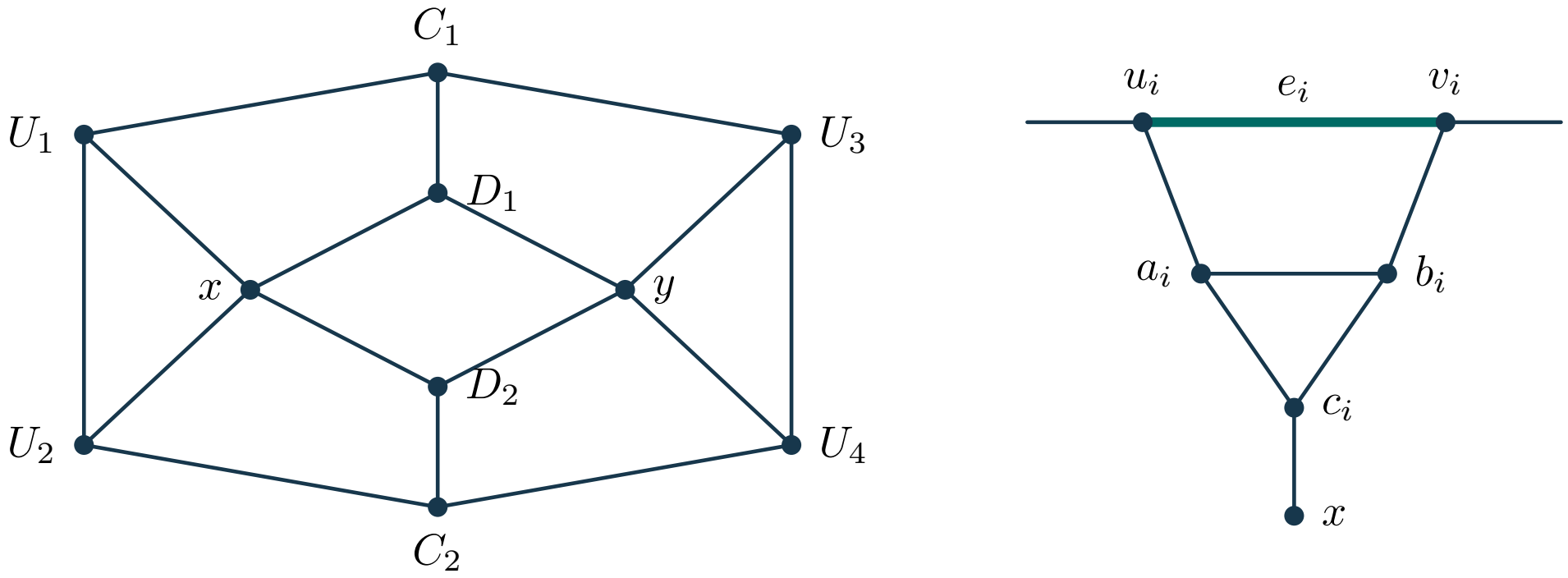
\begin{figure}[htbp]
\centering
\begin{tikzpicture}[font=\small,x=1cm,y=1cm]
\begin{scope}
\coordinate (u1) at (0,1.25); \coordinate (u2) at (0,-1.25);
\coordinate (u3) at (5.7,1.25); \coordinate (u4) at (5.7,-1.25);
\coordinate (x) at (1.34,0); \coordinate (y) at (4.36,0);
\coordinate (c1) at (2.85,1.75); \coordinate (c2) at (2.85,-1.75);
\coordinate (d1) at (2.85,.78); \coordinate (d2) at (2.85,-.78);
\draw[edge] (u1)--(c1)--(u3)--(u4)--(c2)--(u2)--cycle;
\draw[edge] (u1)--(x)--(u2) (u3)--(y)--(u4) (x)--(d1)--(y)--(d2)--cycle
(c1)--(d1) (c2)--(d2);
\foreach \n/\lab/\dir in {u1/U_1/left,u2/U_2/left,u3/U_3/right,u4/U_4/right,x/x/left,y/y/right,c1/C_1/above,c2/C_2/below,d1/D_1/right,d2/D_2/right}
\node[pt,label=\dir:$\lab$] at (\n) {};
\end{scope}
\begin{scope}[shift={(9.75,0)}]
\draw[edge] (-2.15,1.35)--(-1.22,1.35) coordinate (u)--(-.75,.13) coordinate (a)
--(.75,.13) coordinate (b)--(1.22,1.35) coordinate (v)--(2.15,1.35);
\draw[edge] (a)--(0,-.95) coordinate (c)--(b) (c)--(0,-1.82) coordinate (h);
\draw[markedge] (u)--node[above]{$e_i$}(v);
\foreach \n/\lab/\dir in {u/u_i/above,v/v_i/above,a/a_i/left,b/b_i/right,c/c_i/right,h/x/right}
\node[pt,label=\dir:$\lab$] at (\n) {};
\end{scope}
\end{tikzpicture}
\caption{The graph $G_1$ for $k=4$ (left) and the two expansions at a leaf
incident with $x$ (right). The thick edge is prescribed. Each $D_j$ on
the left is also expanded once.}\label{fig:lower}
\end{figure}

To \emph{expand} a cubic vertex, replace it by a triangle and
attach its three former edges to distinct vertices of the triangle.
Expand each $U_i$ and mark the edge $e_i=u_iv_i$ between the two
vertices receiving perimeter edges. Expand the third vertex into
a triangle $a_ib_ic_i$, joining $a_i$ to $u_i$, $b_i$ to $v_i$ and
$c_i$ to the hub (Figure~\ref{fig:lower}). Finally expand every $D$.
The resulting graph $H$ is simple and planar. Draw the two paths
$xDy$ on opposite sides of $xy$, joining each $D$ outwards to its
$C$. All expansions are local.

\subsection{The perfect matchings through the marks}
\noindent Fix a leaf $i$ and direct the tree away from it. We show that
$e_i$ lies in a unique perfect matching. The edge $e_i$ covers
$u_i,v_i$, so the triangle $a_ib_ic_i$ must use its only remaining
attachment, from $c_i$ to the hub. This forces $a_ib_i$ and rules
out both perimeter edges at leaf $i$. We will show that each hub
is matched on its incoming branch and that the corner between its
two outgoing branches is forced.

Consider a directed hub edge $xy$ with $x$ already matched on
its incoming branch. Let $W$ consist of the hubs on the $y$ side,
their five-vertex leaf subgraphs, and both vertices $C$ and both
expanded $D$ triangles for each hub edge on that side, excluding
$xy$. With $h$ hubs and $h+1$ leaves we have
$|W|=h+5(h+1)+8(h-1)=14h-3$.

The perimeter vertices of $W$ form one interval between the two
vertices $C$ of $xy$. Thus four edges leave $W$, two from $y$ to
the triangles of $xy$ and two perimeter edges to these vertices $C$.
Since $x$ is matched on its incoming branch, each triangle of $xy$
can use only the attachments to $y$ and to its own $C$. It must
use exactly one of them by parity. If neither triangle used $y$,
both vertices $C$ would be matched to their triangles and the odd
cut of $W$ would be missed. Thus exactly one triangle uses $y$.
At most one perimeter edge of the cut can still be used. Using it
would give two matching edges across an odd cut. Hence the free
$C$ uses its perimeter edge on the $x$ side.

It follows inductively that each hub is matched on its incoming branch.
At a nonroot leaf the hub edge is unavailable. Exactly one perimeter
edge must be used, by parity. If it meets $u_j$, the remaining edges
are $v_jb_j,a_jc_j$, and the other choice is symmetric.
At each hub the two corners touching the incoming branch are unavailable.
Each outgoing branch needs one corner there, so the corner joining
the two outgoing branches is forced. This specifies the free $C$ on
each outgoing hub edge and the choice at each outgoing leaf. Conversely,
selecting just these corners and completing the branches by the rules
above matches every vertex exactly once. A triangle with one prescribed
external attachment has a unique completion. Thus $e_i$ lies in exactly
one perfect matching $M_i$.

Each of the three branches at a hub contains a leaf. Rooting
the tree in each branch in turn realizes all three corners.
For either triangle on $xy$, a root in one of the two other
branches at $x$ leaves its $C$ free and makes the triangle use
$y$. A root in the other makes it use $C$. By symmetry a root
on the $y$ side can make it use $x$. These choices cover the
triangle and its attachments. At each leaf the root and the two
nonroot choices cover all edges. Thus $\bigcup_i M_i=E(H)$, so
$H$ is matching covered and minimal by Lemma~\ref{lem:forced}.

\subsection{The brick property and the count}
\noindent If two perimeter vertices of $G_1$ are deleted, the network of hubs and
$D$ vertices remains connected and every surviving perimeter vertex
meets it. If at most one perimeter vertex is deleted, the remaining
perimeter is connected. Each surviving hub has three internally disjoint
paths to distinct perimeter vertices, one along each branch, using
either a leaf or a $D$. At least one survives. A surviving $D$ reaches
its $C$ or, if that vertex was deleted, a surviving hub. Thus $G_1$ is
3-connected. Expanding a cubic vertex with distinct neighbours preserves
3-connectivity. If no new vertex is deleted, contract the intact triangle
to see this. Otherwise the outside is connected after the remaining
deletions, and the surviving part of the triangle has a surviving
attachment.

Two operations preserve bicriticality. First, expand a vertex
$v$ into a triangle, dividing its edges into three nonempty groups.
For two deletions outside, lift a matching of the old graph after
the deletions. For one inside and one outside, delete $v$ and the
outside vertex instead, then pair the two surviving triangle vertices.
For two inside, match the survivor to a neighbour $w$ and use
bicriticality with $v,w$ deleted.

Second, \emph{splice} two disjoint bicritical graphs at vertices of
equal degree. Delete these vertices and pair their incident edges
to join the exposed ends. For one deletion on each side, match each
side internally. For two on one side, take a perfect matching of that
factor after the deletions. Its edge at the splice vertex determines
a joining edge, and bicriticality completes the other side.

For $k=3$ we have $G_1=K_4$. A larger tree is obtained from a smaller one
by replacing a leaf by a hub with two new leaves, as is seen by removing
an end hub of the tree induced by the hubs. In the graph $G_1$ for the smaller tree, double
the edge from the relevant leaf $U$ to its hub $x$. This preserves
bicriticality. To build the new part, start with $K_{2,4}$ with parts
$\{p,q\}$ and $\{C_1,D_1,C_2,D_2\}$ and add $C_1D_1,C_2D_2$.
The resulting graph is bicritical. Deleting both $p,q$ leaves the two
added edges. Deleting one vertex from each part leaves one intact added
edge and a pair that can be matched. Deleting two vertices from the
larger part leaves a spanning $K_{2,2}$. Expand $q$ into the triangle
$U_1,U_2,y$, giving $C_j$ to $U_j$ and both $D_j$ to $y$.
Splice at $U$ and $p$, joining the former perimeter edges to $C_1,C_2$
in order and the two edges from $x$ to $D_1,D_2$. This produces exactly
the new perimeter segment $C_1U_1U_2C_2$ and the new hub $y$.
Induction proves bicriticality of $G_1$, and the expansions preserve it.

Finally $G_1$ has $6k-14$ vertices. We perform two triangle expansions
at each leaf and one at each of the $2(k-3)$ vertices $D$.
Each expansion adds two vertices. Every nonhub is cubic.
A hub with $j$ hub neighbours has degree $3+j$. Consequently
\[
 |V(H)|=14k-26,\qquad 2|E(H)|=3|V(H)|+2(k-3),\qquad c(H)=8k-15.
\]
Choosing the hub tree to be a path, possibly a single vertex, and
supplying the missing leaves gives $\Delta(H)\le5$. This proves
Proposition~\ref{prop:lower}.

\section{Cuts, dependence and dimension}\label{sec:dim}
\noindent We now turn to the upper bound. Let $\dd(X)$ be the cut with
nonempty shores $X$ and $\overline X$. The size of either shore
and the number of cut edges in any perfect matching have the same
parity. We call the cut even or odd accordingly.

\subsection{Even two-edge cuts}
\noindent A matching covered graph with at least two edges has no bridge. A bridge
would be forbidden or compulsory by parity, and both ends of a compulsory
edge have degree one. There is no cut vertex either. In the graph
obtained by deleting a vertex $v$, a perfect matching of the original
graph shows that just one component is odd. Every neighbour of $v$
must lie in that component, by matching coverage.

\begin{lemma}\label{lem:split}
For any fixed $\lambda\ge1$, to prove
$c(H)-1\le\lambda(k-2)$ for all $H$ minimal for $k\ge2$ marks, it
suffices to prove it in the absence of even two-edge cuts. The same
reduction holds within the bipartite graphs.
\end{lemma}
\begin{proof}
Induct on $|V(H)|$. Each shore of an even two-edge cut is connected
and has distinct cut ends, since $H$ has no bridge or cut vertex.
Join the two ends on each shore to form graphs $H_1,H_2$ with new
edges $a,b$, respectively. A perfect matching uses both cut edges or neither,
and both choices occur since a cut edge can be used or avoided.
Project to the two shores, using $a,b$ in the first case only.
Conversely, any two perfect matchings of the same type glue.
Thus $H_1$ and $H_2$ are matching covered and
$c(H)-1=(c(H_1)-1)+(c(H_2)-1)$.

If $H$ is bipartite, a perfect matching avoiding the cut shows that each
shore is balanced. A perfect matching using the cut then shows that
the cut ends on each shore have opposite colours.

If both shores contain internal marks, give each its internal marks and
its added edge. Each graph is minimal for these marks. Indeed, a smaller
conformal witness on one side could be glued to the full graph on the
other. Both added edges can be used or avoided, as the witness contains
at least two edges. Hence the result is matching covered, is connected
by the absence of bridges in the factors, and keeps the outside matching.
It contains the original marks, including all cut marks. This contradicts
minimality. Let $k_i$ be the number of marks in $H_i$ for $i=1,2$. Then
$(k_1-2)+(k_2-2)\le k-2$, so induction suffices.

On a shore with no internal mark, a conformal cycle through its added
edge exists. Take the component through this edge in the symmetric
difference of matchings using and avoiding it. Gluing as above shows
that the entire factor is that cycle. If neither shore has an internal
mark, $H$ is a cycle. Otherwise $H$ is obtained from the other factor by
replacing its added edge by an odd path. Transfer any cut marks to the
added edge, counting it only once. At least two marks remain, since
merging two cut marks still leaves an internal mark. The smaller factor
is minimal for the transferred marks. To see this, lift any proper
witness containing the added edge by the same odd path replacement.
A matching using that edge takes the odd positions, and one avoiding it
takes the even positions, so all path edges are covered. If the edge is
absent from the witness, lift the outside matching by the odd positions
if it uses the edge, and otherwise add the even positions. Either lift
contradicts minimality. Odd path replacement preserves $c$, and the
induction follows.
\end{proof}

\subsection{Which edges must be forced by marks?}

\noindent Two edges belong to the same class if they force each other,
that is, if they occur in exactly the same perfect matchings.
Put $I\le J$ if an edge of $I$ forces an edge of $J$. This is a
partial order on the classes, since forcing is transitive.
A class is minimal precisely when no edge outside it forces an
edge in it.

\begin{theorem}[Lucchesi and Murty {\cite{LM,N}}]\label{thm:min-class}
In a matching covered graph, every minimal class with at least
three edges contains both edges of an even two-edge cut.
\end{theorem}

\begin{lemma}\label{lem:force}
Let $H$ be minimal for $S$, where $|S|\ge2$. If $H$ has no even
two-edge cut, every edge of $H$ is forced by a mark.
\end{lemma}
\begin{proof}
Fix an edge $f$ and choose a minimal class $I$ below or equal to
the class of $f$. Every edge of $I$ forces $f$. Since $H$ has no
even two-edge cut, Theorem~\ref{thm:min-class} gives $|I|\le2$.

Every edge outside $I$ lies in a perfect matching avoiding $I$.
Otherwise it would force an edge of $I$, contrary to minimality.
Such a matching exists since no edge is compulsory.
Thus every component of $H-I$ is even and matching covered. If there
were more than one component, the boundary of one would have size
at most two. It cannot have size one since $H$ has no bridge, or
size two since the cut is even. Hence $H-I$ is a proper spanning
matching covered subgraph. Minimality of $H$ gives $I\cap S\ne
\varnothing$, so a mark forces $f$.
\end{proof}

\subsection{Separating cuts and the tree of pieces}
\noindent An odd cut is \emph{separating} if each edge lies in a perfect
matching crossing the cut once. Equivalently, contracting either
shore and deleting loops gives a matching covered graph. Indeed,
we can splice matchings through the same cut edge. A cut is
\emph{tight} if every perfect matching crosses it once. In a
matching covered graph every tight cut is separating.

In a matching covered graph of order at least four, split repeatedly
at separating cuts with both shores of size at least three. Keep
both contractions. Each has smaller order and at least four vertices.

The final graphs, or \emph{pieces}, form a tree $\decompTree$. Each split
replaces a node by two adjacent nodes. Old attachments stay on
the side containing their attachment vertex. The new contraction
vertices are \emph{ports}. At the corresponding tree edge, or
\emph{link}, the original cut edges pair the edges at the two ports.
Splicing there reverses the split. Vertices other than ports are original.
Each original edge follows the tree path between the pieces containing
its ends. We keep its identity throughout, even for parallel edges.
Cuts lift with the same size and shore parity since each contracted
shore is odd. Thus the pieces inherit the absence of even two-edge cuts.

Perfect matchings of the pieces that agree at paired ports give a
\emph{compatible} perfect matching. Such choices on a connected
subtree extend to the whole tree. Add one piece at a time, using
the chosen edge at the shared port. Each piece is matching covered,
so this is always possible. Thus every edge lies in a compatible
matching. Once a port edge is fixed, we can match the two sides
independently. The same holds for subtrees with exterior links
left as ports.

\subsection{Perfect matchings in the pieces}

\noindent We use two matching theorems to describe the pieces.
For a graph $G$, let $o(G)$ be the number of components of odd order.

\begin{theorem}[Tutte {\cite{Tutte}}]\label{thm:tutte}
A graph $G$ has a perfect matching if and only if
$o(G-U)\le |U|$ for every $U\subseteq V(G)$.
\end{theorem}

The \emph{perfect matching polytope} of $G$ is the convex hull of the
incidence vectors of its perfect matchings. For $F\subseteq E(G)$
let $x(F)=\sum_{e\in F}x_e$, and let $\dd(v)=\dd(\{v\})$.

\begin{theorem}[Edmonds {\cite{Edmonds}}]\label{thm:edmonds}
Let $G$ have even order. A vector $x\in\mathbb R^{E(G)}$ belongs
to its perfect matching polytope if and only if
\[
 x\ge0,\qquad x(\dd(v))=1\quad(v\in V(G)),\qquad
 x(\dd(U))\ge1\quad(U\subseteq V(G),\ |U|\text{ odd}).
\]
\end{theorem}

For a piece, we can omit the odd-cut inequalities. We call an odd
cut \emph{nontrivial} if each shore has at least three vertices.
By construction, no such cut in a piece is separating.

\Needspace{9\baselineskip}
\begin{lemma}\label{lem:pieces}
Every piece $G$ has the following properties.
\begin{enumerate}[label=(\roman*)]
\item If $|V(G)|\ge6$, each vertex has at least three distinct neighbours.
On four vertices the underlying simple graph is $C_4$ or $K_4$.
\item If $G$ is nonbipartite, it is bicritical.
\item Its perfect matching polytope is given by
$x\ge0$ and $x(\dd(v))=1$ for all $v\in V(G)$.
\end{enumerate}
\end{lemma}
\begin{proof}
A vertex with only one neighbour would force its neighbour to be matched
to it in every perfect matching, which is impossible on at least four
vertices. With exactly two neighbours, every perfect matching pairs the vertex with one of
them and sends the other outside the triple. This gives a tight cut,
nontrivial at order at least six. On four vertices
the graph is a union of at least two of the three possible pairings.

For (ii), suppose $G-\{x,y\}$ has no perfect matching.
By Theorem~\ref{thm:tutte}, some $W\subseteq V(G)\setminus\{x,y\}$
satisfies $o(G-\{x,y\}-W)>|W|$. The number of odd components has
the parity of the order of the graph. Since $|V(G)|$ is even, this
number is at least $|W|+2$. Let $U=W\cup\{x,y\}$. Then
$o(G-U)\ge |U|$, with equality by Theorem~\ref{thm:tutte} applied to $G$.

Every perfect matching must therefore match the vertices of $U$
to distinct odd components of $G-U$. Since every edge is covered,
$U$ is independent and no even component can meet $U$ by an edge.
Connectedness rules out even components. An odd component of order
at least three would have a nontrivial tight cut, since $|U|\ge2$
and there is another odd component. Thus all components are singletons
and $G$ is bipartite. This proves (ii).

For (iii), let $p$ be the average of all perfect matching vectors of
$G$. Every coordinate is positive. Also $p(C)>1$ for each nontrivial
odd cut $C$, since equality would make $C$ tight. Suppose a nonnegative vector
satisfies the degree equations but violates an odd-cut inequality. On the segment
from $p$ to this vector, let $z$ be the first point with $z(C)=1$
for some nontrivial odd cut $C$. All coordinates of $z$ are still
positive, and all odd-cut inequalities hold there.

By Theorem~\ref{thm:edmonds}, $z$ is a convex combination of perfect
matching vectors. Each matching with positive coefficient crosses
$C$ exactly once, since each crosses it at least once and $z(C)=1$.
Together these matchings cover every edge, so $C$ is separating,
a contradiction.
\end{proof}

\subsection{The dimension bound}
\noindent Root the tree at a piece containing an original vertex of degree $d$.
Use that vertex as the \emph{top} $u$ of the root piece, and the port
to the parent as the top of any other piece. For a piece $G$ we use the notation
\begin{equation}\label{eq:data}
 t_G=d_G(u),\qquad r_G=|V(G)|-1,\qquad
 p_G=|E(G-u)|-r_G+1-\ep_G ,
\end{equation}
where $\ep_G$ is one for a nonbipartite piece and zero otherwise.
The same convention applies to a subtree rooted at its top port.
We often omit the subscript $G$. The graph $G-u$ is connected since $G$ has no cut vertex.
In the nonbipartite case it has minimum degree at least two by
Lemma~\ref{lem:pieces}, so $p_G\ge0$ in both cases.

\begin{lemma}\label{lem:dimension}
Suppose $k$ edges force every edge of a matching covered graph $H$ of
order at least four. Let $D$ be the dimension of the convex hull $\PP$
of its compatible perfect matchings. Then
\begin{equation}\label{eq:dimension}
 D=c(H)-b=d-1+P\le k-1,\qquad
 b=\sum_{G\in V(\decompTree)}\ep_G,\quad P=\sum_{G\in V(\decompTree)}p_G.
\end{equation}
\end{lemma}
\begin{proof}
\noindent\emph{Gluing compatible matchings.}
The polytope $\PP$ is given by local nonnegativity and degree equations,
with the coordinates at paired ports identified. By Lemma~\ref{lem:pieces}(iii),
each local vector is a convex combination of incidence vectors of
perfect matchings. Use the coefficients as probabilities.
Sample at the root first. At each child
sample from its distribution conditioned on the port edge already
chosen. The marginals agree, so the resulting compatible matching has
the prescribed expectations.

\noindent\emph{Computing the dimension.}
There is a positive feasible vector, obtained by averaging compatible
matchings. Thus the local dimensions are determined by the degree
equations. A dependence among their rows assigns opposite coefficients
to adjacent vertices, giving one degree of freedom for a bipartite
piece and zero otherwise. Hence the local dimension is
$c(G)-\ep_G=t_G-1+p_G$. Gluing at degree $t$ subtracts $t-1$ from
the sum of the two dimensions. Both projections are onto the full
simplex of port choices, so the equations have rank $t-1$ on the
translation spaces, and the positive vector ensures no further loss.
For each nonroot piece the term $t_G-1$ cancels in the gluing,
leaving $d-1+\sum_G p_G$. By counting vertices and edges, the
cyclomatic numbers also add with subtraction of $t-1$. This gives
the other expression $c(H)-b$ for the dimension.

\noindent\emph{Bounding the dimension by the number of marks.}
Suppose $D\ge k$. Among the directions parallel to the affine hull
of $\PP$, choose a nonzero vector $y$ with the same coordinate on
all $k$ marks. This is possible since equality of these coordinates
imposes only $k-1$ linear equations. Replace $y$ by $-y$ if necessary
so that this common value is nonnegative.

Let $p$ be a positive point of $\PP$. Move from $p$ in direction $y$
until a coordinate $x_f$ first becomes zero. Such a point $x$ exists
because $\PP$ is bounded and, within its affine hull, is defined by
nonnegativity. Every mark still has positive coordinate. But a mark
$a$ forcing $f$ satisfies $x_a\le x_f$ throughout $\PP$, since this
holds for every compatible perfect matching. This contradiction gives
$D\le k-1$.
\end{proof}

\begin{corollary}\label{cor:bip}
For bipartite matching covered graphs the least uniform bound is $k-1$
for every $k\ge1$.
\end{corollary}
\begin{proof}
For $k\ge2$ reduce by Lemma~\ref{lem:split} with $\lambda=1$.
On two vertices minimality leaves just the marks. Otherwise use
Lemma~\ref{lem:force}. In either shore of a separating cut the colour
classes differ in size by one, and every cut edge has its end in the
larger class, since it can be the sole crossing edge. Thus the
contractions stay bipartite and $b=0$ in Lemma~\ref{lem:dimension}.
For equality join two vertices by $k\ge2$ internally disjoint paths of
length three and mark all edges at one common end. Each mark belongs
to a unique perfect matching, and together these matchings cover the
graph. Apply Lemma~\ref{lem:forced}. The case $k=1$ is immediate.
\end{proof}

\subsection{A bound for near-bipartite bricks}

\noindent An edge of a matching covered graph is \emph{removable} if
deleting it leaves a matching covered graph. A brick is
\emph{near-bipartite} if deleting two edges leaves a bipartite
matching covered graph. Zhang, Lu, Wang and Yuan~\cite{ZLWY}
proved that in a near-bipartite brick of order at least six,
every vertex is incident with at most two nonremovable edges,
with at most six exceptions, all of degree three.

\begin{corollary}\label{cor:near}
If a near-bipartite brick $H$ is minimal for a set $S$ of $k$ marks,
then $c(H)\le k+3$.
\end{corollary}
\begin{proof}
Let $n=|V(H)|$. For $n\ge6$, counting incidences in the result
above gives at most $(2n+6)/2=n+3$ nonremovable edges. For $n=4$
there are at most six, since every edge with a parallel copy is
removable.

Choose $e,f$ so that $H-\{e,f\}$ is bipartite and matching
covered. Its two parts have equal size. Since $H$ is nonbipartite,
one of $e,f$, say $e$, has both ends in one part. A perfect matching
through $e$ needs an edge within the other part, which can only
be $f$. Thus every perfect matching uses both or neither. Neither
edge is removable, and at least one is marked since deleting both
leaves a spanning matching covered graph. Every removable edge is
marked by minimality. Hence $H$ has at most $k-1$ removable edges,
and $c(H)\le(n+3)+(k-1)-n+1=k+3$.
\end{proof}

The hypothesis here concerns the minimal subgraph $H$ itself.

\section{The retained tree and its chains}\label{sec:tree}

\noindent Let $H$ be minimal for its $k\ge2$ marks. Assume that $H$ has no
even two-edge cut. If $H$ has two vertices, only the $k$ marks
remain, so $c(H)=k-1$. If $H$ is a cycle, then $c(H)=1$. Otherwise
choose a root as in~\eqref{eq:data} with $d\ge3$.
Lemmas~\ref{lem:force} and~\ref{lem:dimension} give
\begin{equation}\label{eq:budget}
                   d+P\le k .
\end{equation}
Thus $k\ge3$. Since $c(H)=D+b$ and $D\le k-1$, it remains to
bound $b$. We first set aside branches with no internal mark.
The remaining tree may still have long chains in which each
piece adds one to $b$ even though $p_G=0$.

\subsection{Branches and their top edges}

\noindent The \emph{branch} at a nonroot piece consists of that piece and
all its descendants, joined at their ports. We keep the top port
of the first piece. The rest of the branch is its \emph{interior}.
A mark is \emph{internal} if both its ends lie in the interior.

The next lemma lets us use the top edges of a branch as marks.

\begin{lemma}\label{lem:nomark}
If a branch has no internal mark, the edges at its top port force
all its edges. All its $p_G$ vanish. Its top degree is at least three,
and at degree three the branch consists of a single $K_4$.
The same conclusions hold for the entire rooted graph if all marks
meet the root vertex.
\end{lemma}
\begin{proof}
For an internal edge $f$, choose a mark forcing $f$ and a
compatible matching through that mark. Let $e$ be the edge used
at the top port. Any perfect matching of the branch through $e$
extends with the same exterior and keeps the mark, even if the
mark is $e$. Thus $e$ forces $f$. Each top edge forces itself.
For the whole graph the claim follows from Lemma~\ref{lem:force}.

Regard the top port as a vertex of the branch. The branch is
connected, and each edge belongs to a compatible perfect matching
by extending a choice in its piece along the subtree. Thus the
branch is matching covered, with the same pieces. Using its $t$
top edges as marks, Lemma~\ref{lem:dimension} gives
$t-1+\sum p_G\le t-1$. Since $p_G\ge0$, each $p_G$ is zero.

Let $u$ be the top of a piece $G$ in the branch. If $G$ is
nonbipartite, $G-u$ is connected with minimum degree at least
two and $|E(G-u)|=r_G$. Thus it is a cycle. Every vertex on it
is adjacent to $u$ by Lemma~\ref{lem:pieces}(i). If $G$ is bipartite,
$G-u$ is a tree. A leaf has at most two neighbours in $G$, so
the same lemma gives underlying graph $C_4$. Hence $G-u$ is a
simple path of length two. Both multiplicities at $u$ are at least
two, since a single edge and its opposite would form an even
two-edge cut.

Thus the top degree is at least three. At degree three the cycle
is a triangle with one edge from each vertex to $u$. The first
piece is a simple $K_4$ and any child also has top degree three.

If this first tetrahedron has a child, splice the two tetrahedra
to obtain a triangular prism. Let $f$ be the edge of the new
triangle opposite its attachment to $u$. In a matching using just
one of the three joining edges, $f$ occurs only when that attachment
is used. Thus the attachment is the only top edge that could force
$f$. But the three joining edges together form a perfect matching
which keeps the attachment and omits $f$. Each of these choices
extends through any remaining branches, a contradiction.
\end{proof}

\Needspace{7\baselineskip}
\subsection{Two choices of a retained subtree}

\noindent Both choices below keep the root.
\begin{enumerate}[label=(\alph*)]
\item\label{it:main} \emph{The original tree.} If some mark avoids
the root vertex, retain the pieces whose branches have an internal
mark. At the root, use the root vertex as the top port.
\item\label{it:local} \emph{A branch with no internal mark.}
Lemma~\ref{lem:nomark} settles top degree three. If the branch
has top degree $d\ge4$, root it at its top port and mark all $d$
top edges.
Retain the pieces of top degree at least four. They form a subtree
since a piece of top degree three has no descendants. This rule
also applies to the whole graph if all marks meet the root vertex.
\end{enumerate}

If we retain a piece but omit a child, the branch at that child
is an \emph{omitted branch}. It has no internal mark. Contract its interior to the corresponding
port of the parent. All marks survive in the \emph{contracted graph}, possibly
with new ends. Every perfect matching lifts by matching each omitted
branch through its chosen top edge. Thus a mark still forces every
surviving edge it forced before.

At top degree three the omitted interior is a triangle by
Lemma~\ref{lem:nomark}. Each attachment determines a unique completion.
We test forcing of edges of this \emph{omitted triangle} before
contraction.

\subsection{Port degrees and the pieces on a chain}

\noindent To detect chains with $p_G=0$, we also keep track of port degrees.
Put $\pos{z}=\max\{0,z\}$ and $x_G=\pos{t_G-3}$. Let $q_G$ count
the retained children of $G$. We denote a child of $G$ by $G'$. Call $G$ a leaf if $q_G=0$, a unary
piece if $q_G=1$, and a branching piece if $q_G\ge2$.

By~\eqref{eq:data}, $G-u$ has $r_G-1+\ep_G+p_G$ edges, so $p_G$
contributes $2p_G$ to its degree sum. Set
\begin{equation}\label{eq:ell}
          \ell_G=x_G+2p_G-\sum_{G'\text{ retained child of }G}x_{G'}.
\end{equation}
This bounds both the excess at omitted children and the order of $G$. We have
\begin{equation}\label{eq:local}
   \ell_G\ge \sum_{G'\text{ omitted child of }G}x_{G'},\qquad
   r_G\le 3+\ell_G,\qquad
   \sum_{G\text{ retained}}\ell_G=d-3+2\sum_{G\text{ retained}}p_G .
\end{equation}
Here $d$ is the top degree in the tree being considered, always at
least three. For pieces other than those with underlying $C_4$, all
degrees are at least three and
\[
             \sum_{v\ne u}(d_G(v)-3)=t_G+2p_G+2\ep_G-2-r_G .
\]
The child ports form a subset of these vertices. Subtracting the
sum over retained children from $x_G+2p_G$ therefore gives
\[
 \ell_G\ge r_G-3+\sum_{G'\text{ omitted child of }G}x_{G'} ,
\]
since $x_G\ge t_G-3$ and $\ep_G\le1$. This proves the first two
inequalities. For $C_4$ start with its four simple edges. Adding
the extra edges at $u$ creates at most $\pos{t_G-3}$ total positive
excess over three at the two neighbours of $u$. The $p_G$ extra edges
away from $u$ create at most $2p_G$ more. Here $r_G=3$.
For the last identity, every $x_{G'}$ except the one at the root
occurs once with each sign in the sum of~\eqref{eq:ell}.

Call a retained piece \emph{special} if $q_G\ne1$, if $\ell_G>0$,
or, in case~(a), if it contains an endpoint of a mark in the
contracted graph. Only endpoints count, even if a mark passes
through several pieces. In case~(b) we ignore marked endpoints.

Let $a$ count the special pieces. There are fewer branching pieces
than leaves, and~\eqref{eq:local} bounds the number with $\ell_G>0$.
The remaining pieces, called \emph{switches}, are unary. They
contribute nothing to $\sum_G(q_G-1)=-1$, so
\begin{equation}\label{eq:sumq}
                       \sum_{G\text{ special}}q_G=a-1 .
\end{equation}
\begin{lemma}\label{lem:switch}
Each switch is a $K_4$ with the edge between its top $u$ and
its retained child port $w$ replaced by $t-2$
parallel edges. The other two vertices have degree three. Each is an
original vertex or stands for a single omitted triangle.
\end{lemma}
\begin{proof}
Here $\ell_G=0$ and $q_G=1$, so $r_G=3$. Starting with a simple $C_4$
or $K_4$, the extra edges at $u$ raise any other degree to at most $t$,
and the remaining $p_G$ edges raise it to at most $t+p_G$. Thus the
child excess is at most $x_G+p_G$. Equation~\eqref{eq:ell} forces
$p_G=0$. In the $C_4$ case both multiplicities at $u$ are at least
two, so $t\ge4$ and all other degrees are strictly smaller than $t$,
contrary to $\ell_G=0$. In the $K_4$ case $d_G(w)\ge3$, so
$\ell_G=0$ gives $d_G(w)=t$. Every extra edge must join $u$ to $w$.
Lemma~\ref{lem:nomark} applies at the other two vertices.
\end{proof}

In case~(a) let $s$ count the switches and $X$ the triangles
omitted at switches. Each contributes one to $b$ by
Lemma~\ref{lem:switch}. For an omitted child $G'$, let $b(G')$
count the nonbipartite pieces in its branch. Thus
\begin{equation}\label{eq:splitb}
 b=s+X+\sum_{G\text{ special}}
    \left(\ep_G+\sum_{G'\text{ omitted child of }G} b(G')\right).
\end{equation}
Sections~\ref{sec:tracks} and~\ref{sec:forest} bound $s+X$.
Section~\ref{sec:branches} bounds $b(G')$ by the top degree of $G'$.

\section{Matching changes along the tree}\label{sec:tracks}

\noindent A chain of switches can grow without changing the port degree.
To bound its length, we use the fact that a matching change cannot
keep a mark and remove an edge it forces. This restricts the order
of two changes along the chain (Lemma~\ref{lem:order}).

Let $A,B$ be the two vertices of a switch other than its top $u$
and child port $w$ (Lemma~\ref{lem:switch}). We call $A,B$ the
\emph{side vertices}, $AB$ the \emph{rung}, and an omitted triangle
at either vertex a \emph{side triangle}. Call $uA,uB$ the
\emph{inputs} and $Aw,Bw$ the \emph{outputs}.

\begin{figure}[htbp]
\centering
\begin{tikzpicture}[font=\small,x=1cm,y=1cm]
\foreach \k/\paneltitle in {0/{Position $i$},1/{Position $j$},2/{Direct edge and rung}}{
\begin{scope}[shift={({5.0*\k},0)}]
\coordinate (u) at (-1.55,0); \coordinate (w) at (1.55,0);
\coordinate (A) at (0,.82); \coordinate (B) at (0,-.82);
\draw[draw=gray!80,line width=.55pt] (u)--(A)--(w)--(B)--cycle (A)--(B)
 (u) .. controls (-1.5,-2.09) and (1.5,-2.09) .. (w);
\ifcase\k
\draw[markedge] (u)--(A) (B)--(w);
\or
\draw[markedge] (u)--(B) (A)--(w);
\or
\draw[markedge] (A)--(B) (u) .. controls (-1.5,-2.09) and (1.5,-2.09) .. (w);
\fi
\node[openpt,label=left:$u$] at (u) {};
\node[openpt,label=right:$w$] at (w) {};
\node[pt,label=above:$A$] at (A) {};
\node[pt,label=below:$B$] at (B) {};
\node at (0,-2.03){\paneltitle};
\end{scope}}
\end{tikzpicture}
\caption{Local perfect matchings of a switch. Thick lines are selected.
The curved edge represents one of the $t-2$ possible direct edges from
the top $u$ to the child port $w$.}\label{fig:positions}
\end{figure}
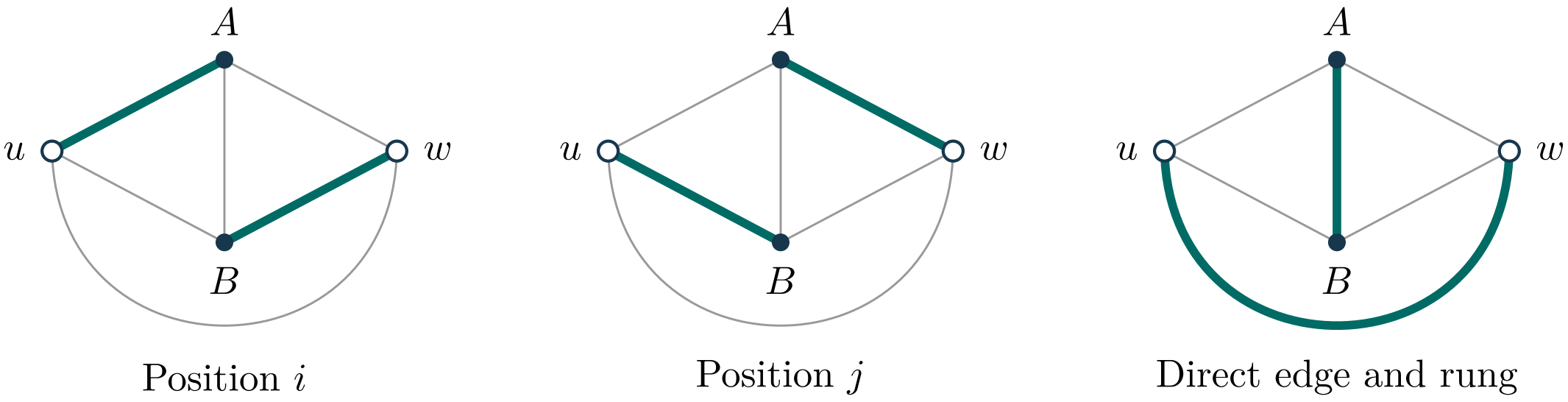

In a perfect matching of the switch, $uA$ occurs exactly when $Bw$
does, and $uB$ exactly when $Aw$ does. We call each pair $(uA,Bw)$
or $(uB,Aw)$ a \emph{position}, listing the input first. The only
other possibility is $AB$ and a direct edge $uw$ (Figure~\ref{fig:positions}).

\subsection{Tracks and their starts}
\noindent Call a link to a retained child \emph{closed} if the parent is
special and has at most one edge from its top to the child port.
All other links are \emph{open}. Delete the closed links for now.
In each component, take the piece nearest the root. The edges at
its top form the \emph{top boundary} of the component.

In each component form an auxiliary graph with one vertex
$(e,f)_{G_1}$ for each position $(e,f)$ of a switch $G_1$.
Join $(e,f)_{G_1}$ to $(f,g)_{G_2}$ if $G_2$ is a descendant of $G_1$ and
the output at $G_1$ and the input at $G_2$ are the same edge $f$
after splicing. In each intervening piece $f$ joins the top to
the next child port. If the piece is special, $f$ has a parallel
edge since the link is open.

Each position has at most one neighbour above and one below,
since an edge can meet a side vertex only at an end of its path
in the tree. A cycle would have a highest position with two
neighbours below it. Thus each component of the auxiliary graph is a path, possibly a
single vertex. We call this path, read down the tree, a \emph{track}.
The \emph{predecessor} of a noninitial position is the switch
containing the preceding position.

The \emph{edges of a track} are the edges in its pairs. A compatible
matching contains all of them or none, since the two edges in each
pair occur together and consecutive pairs share an edge.

A switch \emph{starts} a track if it contains the first position.
Trace the first input upwards in the component. It joins the two
ports of every switch it meets, since otherwise the first position
would have a predecessor. There are two cases.
\begin{itemize}
\item A \emph{boundary start} reaches the top boundary. If the top
degree is $t$, there are at most $t$ such starts.
\item An \emph{internal start} comes from an edge of $G-u$ at a
retained child port of a special piece $G$. Each incidence at
such a port with an open link gives at most one start. An edge
between two such ports can give one start at each end.
\end{itemize}

\begin{figure}[htbp]
\centering
\begin{minipage}[c]{.61\linewidth}
\centering
\begin{tikzpicture}[font=\small,x=1cm,y=1cm,
  outer/.style={draw=ink!80,line width=.85pt,line cap=round},
  selected/.style={markedge}]
\foreach \x/\s in {0/1,2.85/2,5.70/3}{
 \coordinate (A\s) at (\x,1.32);
 \coordinate (B\s) at (\x,0);}
\draw[outer] (-1.12,1.32) node[left]{$e_1$}--(A1);
\draw[outer] (A3)--++(1.12,0) node[right]{$f_4$};
\draw[selected] (A1)--node[midway,above=1pt,text=teal]{$h$}(A2);
\draw[edge] (A2)--node[midway,above=1pt]{$g$}(A3);
\draw[edge] (A1)--(B1) (A2)--(B2);
\draw[selected] (A3)--(B3);
\draw[selected] (B1)--++(-.92,-.55) node[below,text=teal]{$e_2$};
\draw[outer] (B1)--++(.92,-.55) node[below]{$f_1$};
\draw[outer] (B2)--++(-.92,-.55) node[below]{$e_3$};
\draw[selected] (B2)--++(.92,-.55) node[below,text=teal]{$f_2$};
\draw[outer] (B3)--++(-.92,-.55) node[below]{$e_4$};
\draw[outer] (B3)--++(.92,-.55) node[below]{$f_3$};
\foreach \s in {1,2,3}{
 \node[pt,label=above:$A_{\s}$] at (A\s){};
 \node[pt,label=below:$B_{\s}$] at (B\s){};}
\end{tikzpicture}
\end{minipage}\hfill
\begin{minipage}[c]{.38\linewidth}
\centering
\begin{tikzpicture}[x=1cm,y=1cm,font=\small]
\foreach \y/\i in {2.1/1,1.4/2,.7/3,0/4}
 \node[anchor=west,text=ink] at (0,\y){Track $\i$};
\draw[teal,line width=1.5pt] (3.02,1.4)--(4.02,1.4);
\draw[edge] (3.02,.7)--(4.02,.7);
\node[pt,label=left:{$(e_1,f_1)_{G_1}$}] at (3.02,2.1){};
\node[pt,fill=teal,label={[teal]left:{$(e_2,h)_{G_1}$}}] at (3.02,1.4){};
\node[pt,fill=teal,label={[teal]right:{$(h,f_2)_{G_2}$}}] at (4.02,1.4){};
\node[pt,label=left:{$(e_3,g)_{G_2}$}] at (3.02,.7){};
\node[pt,label=right:{$(g,f_3)_{G_3}$}] at (4.02,.7){};
\node[pt,label=left:{$(e_4,f_4)_{G_3}$}] at (3.02,0){};
\end{tikzpicture}
\end{minipage}
\caption{On the left, the thick edges of $M$ are $e_2,h,f_2$ and the rung
$A_3B_3$. The outer ends of the cut edges are omitted.
On the right, each vertex represents a pair of edges. The four
components are the four tracks.}\label{fig:three}
\end{figure}
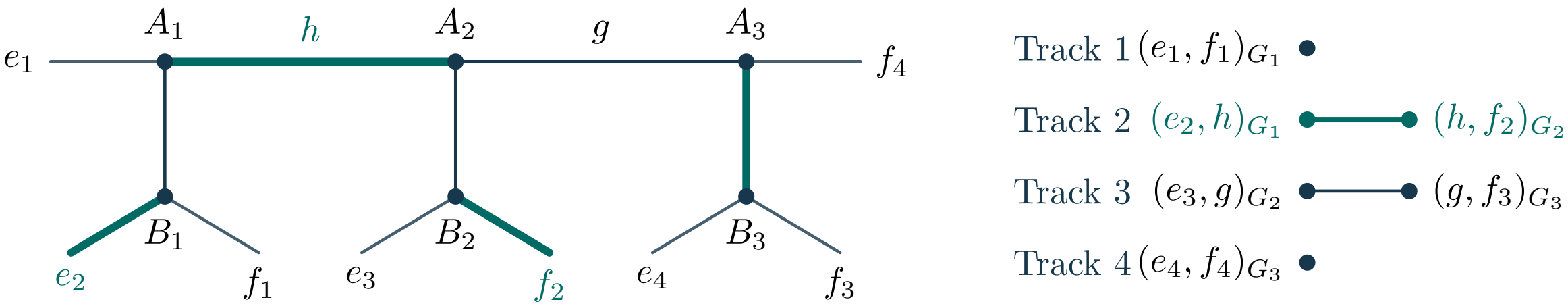

\smallhead{Three switches and four tracks}
In case~(a), suppose a component starts with three consecutive
switches $G_1,G_2,G_3$ of top degree four and has no other switches or
side triangles. Write $A_i,B_i$ for the side vertices of $G_i$ ($i=1,2,3$). Figure~\ref{fig:three} shows the six side vertices
after splicing. The edges $e_1,\ldots,e_4$ cross the cut above $G_1$
and $f_1,\ldots,f_4$ cross the cut below $G_3$.

Let $M$ be a compatible perfect matching containing $e_2$.
It crosses the upper cut once, so $e_1,e_3,e_4\notin M$.
Since $e_2$ covers $B_1$, only $h=A_1A_2$ can cover $A_1$.
Now $h$ covers $A_2$, so only $f_2$ can cover $B_2$.
The edges $e_2,h,f_2$ are the first, third and fifth edges
of the $M$-alternating path $e_2,B_1A_1,h,A_2B_2,f_2$.

In the auxiliary graph, the common edge $h$ makes $(e_2,h)_{G_1}$
and $(h,f_2)_{G_2}$ adjacent. These two vertices form track $2$.
Similarly, $g=A_2A_3$ gives track $3$. The two remaining vertices
are isolated. Thus the auxiliary graph is $2K_1\cup 2K_2$.
In this example we number each position by its track.

\Needspace{6\baselineskip}
\subsection{Which changes are possible?}

\noindent By Lemmas~\ref{lem:force} and~\ref{lem:nomark} and the lifting
argument in Section~\ref{sec:tree}, each edge of the contracted
graph is forced by a mark. A mark \emph{requires} a position if
every compatible matching through the mark uses that position. It then
requires the whole track, as does any mark forcing a track edge.
To disprove forcing, it suffices to find one perfect matching that
keeps the mark and omits the edge, even if it is not compatible.

\smallhead{Location of the mark}
In case~(a) a mark requiring a track lies above its first switch
or below its last. The upper shore is on the parent side of the
first switch (just the top vertex at the root). The lower shore is
on the child side of the last. Take a compatible matching through
the mark. No mark ends at a side vertex, so no track edge or rung
is marked. Each cut along the track, including the end cuts, is
crossed only by the chosen track edge in this matching. Thus the
mark crosses none of them.

If the mark lies between the end cuts, it must lie in a special
edge from the top to the next child port has a parallel edge,
since the link is open. Use that edge instead. Keep the matching
on the rest of this piece and its side branches fixed, and complete
compatibly above and below. This keeps the mark but omits the
edge shared by the two consecutive positions on either side of
this piece, a contradiction.

In case~(b) the marks are precisely the top edges. Each perfect
matching contains exactly one of them.

\smallhead{Left and right changes}
In Figures~\ref{fig:positions} and~\ref{fig:arrow} the top is on the left.
A change at position $i$
of a switch $G$ is \emph{available} if we can make it from every
compatible matching using $i$.
\begin{itemize}
\item A \emph{left change} $L_i(G)$ omits the output and all later
edges of the track. It preserves every selected mark requiring $i$
and lying above the first switch of that track.
\item A \emph{right change} $R_i(G)$ omits the input and all earlier
edges of the track. It preserves every selected mark requiring $i$
and lying below the last switch of that track.
\end{itemize}
\noindent The result must be a perfect matching, though it need
not be compatible. We may work in the contracted graph and lift the
result, or make a change directly inside a side triangle. In case~(b)
we require a left change to preserve the chosen top edge.

\begin{lemma}\label{lem:order}
In case~(a), a left change cannot strictly precede a right change
on the same track. In particular at most one position on a track
admits both changes. In case~(b) no left change is available.
\end{lemma}
\begin{proof}
In case~(a) suppose a left change precedes a right change on a
track. Let $f$ be the earlier output. Take a compatible matching
through a mark forcing $f$. It uses the whole track. If the mark
lies above the track, the left change keeps it and omits $f$.
If it lies below, the right change does the same. Both contradict
forcing.

In case~(b) choose a top edge forcing the output at the given
position. A left change in a compatible matching through this top
edge would keep it and omit the output.
\end{proof}

\subsection{Changes at two successive positions}

\noindent Let the output at $G_1$ be an input at the next switch $G_2$ on its
track. If the other input at $G_2$ passes directly through $G_1$, we
can change the matching at either end of the connecting edge.
We record this by an \emph{ordinary arrow} $G_1\to G_2$ along the track.

If both positions at $G_2$ have predecessors, they cannot have the
same one. Otherwise the two outputs of that switch are the two
inputs at $G_2$. Take a compatible matching through a mark
forcing the upper rung. Neither connecting edge is selected, so the
lower rung is selected as well. The two connecting edges cover exactly
the four ends of the rungs. Exchanging the rungs for these edges keeps
the mark, since neither rung is marked, even in (b). This contradicts
the choice of the mark.

Two predecessors of $G_2$ are comparable ancestors. The input from
the higher one passes directly through the nearer one, so only the
nearer one sends an arrow to $G_2$. With a single predecessor $G_1$,
we draw $G_1\to G_2$ only when the other input passes directly through
$G_1$ from above, possibly from the top boundary.

In Figure~\ref{fig:three} the inputs at $G_2$ are $h$ and $e_3$.
The edge $h$ joins $A_1$ to $A_2$, while $e_3$ reaches $B_2$
from above $G_1$ without meeting $A_1$ or $B_1$. This gives
$G_1\to G_2$ on track $2$. At $G_3$ the inputs are $g$ and $e_4$.
The edge $e_4$ goes straight from above $G_1$ to $B_3$, missing
the side vertices of both $G_1$ and $G_2$. Thus $G_2\to G_3$ on track $3$.

\Needspace{12\baselineskip}
\begin{figure}[htbp]
\centering
\begin{tikzpicture}[font=\small,x=1cm,y=1cm]
\draw[boundary] (1.5,-.94)--(1.5,2.12) (9.4,-.94)--(9.4,2.12);
\coordinate (A) at (2.8,1.32); \coordinate (B) at (2.8,0);
\coordinate (C) at (8,1.32); \coordinate (D) at (8,0);
\draw[edge] (0,1.32) node[left]{$i$}--(A)--(B)--(0,0)node[left]{$j$};
\draw[edge] (C)--(D)--(10.9,0)node[right]{$j$}
 (C)--(10.9,1.32)node[right]{$k'$} (B)--node[above]{$f$}(4.22,0)node[right]{$i$};
\draw[markedge] (A)--node[above,text=teal]{$j$}(C);
\draw[edge,rounded corners=4pt] (0,-.73)node[left]{$k'$}--(6.48,-.73)--(6.48,0)--node[above]{$e$}(D);
\foreach \n/\dir in {A/above left,B/below left,C/above right,D/below right}
 \node[pt,label=\dir:$\n$] at (\n) {};
\node[font=\bfseries\small,text=teal] at (2.8,2.04){$G_1$};
\node[font=\bfseries\small,text=teal] at (8,2.04){$G_2$};
\draw[teal] (3.17,2.04)--(7.52,2.04);
\fill[teal] (7.63,2.04)--+(-5pt,1.8pt)--+(-3.5pt,0pt)--+(-5pt,-1.8pt)--cycle;
\node[gray] at (.58,2.02){above}; \node[gray] at (10.28,2.02){below};
\end{tikzpicture}
\caption{An ordinary arrow along position $j$. The edge $AC$ joins
consecutive positions of a track. The input $e$ at $D$ bypasses $G_1$.
The output $f$ at $B$ may end before it reaches $G_2$.}\label{fig:arrow}
\end{figure}
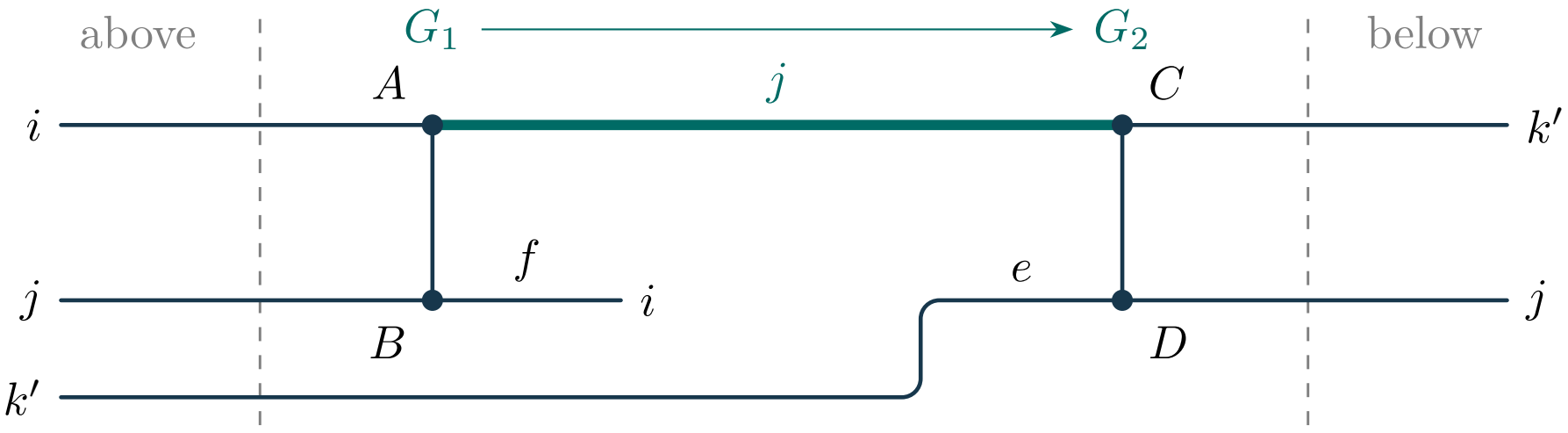

\begin{lemma}\label{lem:arrow}
In Figure~\ref{fig:arrow}, the arrow along $j$ gives $R_i(G_1)$ at the
other position of its tail and $L_{k'}(G_2)$ at the other position of its
head.
\end{lemma}
\begin{proof}
Both changes use the same exchange. Set aside $A$ and $B$.
Choose compatible completions above $G_1$ through $e$ and below
$G_1$ through $f$. The edges $e,AC,f$ all cross the cut below $G_1$.
The lower completion uses $f$ as its only edge across this cut.
It therefore misses both inputs at $G_2$ and uses the rung $CD$.
In particular the lower end of $f$ is distinct from $C,D$.

Keep only the edges internal to the two shores. Besides $A,B$,
this leaves the upper end of $e$ and the lower end of $f$ uncovered.
Remove $CD$. The edges $e,AC,f$ cover exactly the six exposed
vertices. All three now cross the cut below $G_1$. The two changes
differ only in which completion we keep.

For $R_i(G_1)$ keep the original lower completion, which uses $f$.
The only edge lost below $G_1$ is the unmarked rung $CD$. The new upper
completion uses $e$, so it misses the input at $A$ and, by
compatibility there, all earlier edges of its track.

For $L_{k'}(G_2)$ keep the original upper completion, which uses $e$.
The fresh lower completion contains $CD$ and hence misses the output
of $k'$ and all its successors. None is added in the exchange.
In case~(b) we keep the top edge, even if it is $e$ itself.

In case~(a), let a selected mark above the track require $k'$.
If $k'$ has a predecessor, it lies above $G_1$, so the mark also
lies above $G_1$. Suppose the track starts at $G_2$. The edge $e$
passes through $G_1$ and crosses every cut down to $G_2$. The mark
cannot cross these cuts, since $e$ is unmarked. Nor can the mark
end at a side vertex of a switch. If it lay between $G_1$ and $G_2$,
we could replace $e$ at an intermediate special piece by a
parallel edge, as in the location argument. This would keep the
mark but omit the input of $k'$. Thus the mark again lies above
$G_1$, where the matching is unchanged.
\end{proof}

For $G_1\to G_2$ in our example, the edges $AC,e,f$ of
Figure~\ref{fig:arrow} are $h,e_3,f_1$ in Figure~\ref{fig:three}.
Take the upper completion through $e_3$ and the lower one
through $f_1$. After the exchange the six side vertices are
covered by $e_3,h,f_1,A_3B_3$.
The resulting matching crosses the cut below $G_1$ three times.
This gives $R_1(G_1)$ and $L_3(G_2)$. Similarly $G_2\to G_3$ gives
$R_2(G_2)$ and $L_4(G_3)$. Thus $G_2$ has changes on two different
tracks, and $L_3(G_2)$ rules out $R_3(G_3)$ by Lemma~\ref{lem:order}.

\Needspace{7\baselineskip}
\subsection{When the second input starts between the switches}

\noindent Suppose $G_2$ has just one predecessor $G_1$ and receives no ordinary
arrow. Its other input cannot start above $G_1$, since it would
bypass $G_1$. It cannot start at $G_1$ either, since the two positions
would have the same predecessor. It must start at a special piece
$G$ strictly between $G_1$ and $G_2$.
Let $u$ be the top of $G$ and $w$ its child port towards $G_2$.
Let $uw$ be the edge from $G_1$ and $aw$ the other input at $G_2$.

\begin{lemma}\label{lem:extra}
If $G$ is nonbipartite, there is a left change at the position of $G_2$
coming from $G_1$.
\end{lemma}
\begin{proof}
By Lemma~\ref{lem:pieces}(ii), $G-\{u,a\}$ has a perfect matching.
Let $b'$ be the mate of $w$ in this matching. Removing $wb'$ leaves
a perfect matching of $G-\{u,w,a,b'\}$.

Keep the original matching above $G$, including the edge represented
by $uw$. Below $w$ choose a compatible matching through $b'w$.
It uses neither input at $G_2$, so it contains the rung. Remove the
rung and keep the rest of this lower matching. Use all three edges
$uw,aw,b'w$ across the cut at $w$. The first two cover the ends
of the rung at $G_2$. The lower end of $b'w$ is distinct from these
ends, since $b'w$ and the rung belonged to the same matching.

Above the cut, $uw$ keeps its old upper end. The other two edges
use $a$ and $b'$ once each. If either is a port, match its branch
through the chosen edge. Use the matching of $G-\{u,w,a,b'\}$ to
complete the rest of $G$ and its side branches.

The lower matching omitted the output paired with $uw$ at $G_2$
and all later edges of that track. We added none of them. The track starts at
$G_1$ or above it, so we kept all the required upper marks.
\end{proof}

For each such $G_2$ with $G$ nonbipartite, add an \emph{auxiliary root}
and draw an arrow from it to the first position of the track starting
at $G_2$. This arrow gives a left change at the other position, the
one coming from $G_1$, and no right change.

The arrows form a directed forest. Each switch receives at most
one arrow, and each position sends at most one. Ordinary arrows
go down the tree and auxiliary roots receive none. Each tree stays
in one component after we delete the closed links. Assign each
auxiliary root to the component of its child.

A switch without an incoming arrow has at most one predecessor.
If it has none, it starts two tracks. If it has one, the other
input must come from a bipartite special piece strictly between
the predecessor and the switch. In case~(b) this description covers
every switch, since each arrow would give a left change, contrary
to Lemma~\ref{lem:order}.

\section{Counting switches}\label{sec:forest}

\noindent We bound $s+X$ in case~(a) by counting track starts. Each track
starts only once, however many switches it meets. Recall that $a$
counts the special pieces. Let $Z=\sum_{G\text{ special}}\pos{q_G-2}$
count all children beyond the first two at each branching piece.

\begin{proposition}\label{prop:switchcost}
In the tree retained in case~(a),
\begin{equation}\label{eq:switchcost}
                   s+X\le \tfrac{11}{2}d-5
                          +11(a-1)+15P+7Z .
\end{equation}
\end{proposition}

We first show how a side triangle restricts the arrows at its switch.

\begin{lemma}\label{lem:triangle}
In case (a), suppose a side vertex $A$ of a switch receives the input of position
$i$ and sends the output of position $j$. If $A$ stands for a triangle,
then $L_i$ and $R_j$ are available. Neither $R_i$ nor $L_j$ can be
supplied by ordinary or auxiliary arrows. At most one side vertex
stands for a triangle.
\end{lemma}
\begin{proof}
The three attachments at $A$ are the input of $i$, the output of
$j$ and the rung. Use all three. They cover the triangle and the
other side vertex. For $L_i$ keep the original upper part through the
input of $i$ and complete compatibly below through the output of $j$.
The output of $i$ and its successors are absent. For $R_j$ keep the
original lower part through the output of $j$ and complete compatibly
above through the input of $i$. This omits the input of $j$ and its
predecessors. If the other side vertex also represents a triangle,
complete it through the rung.

Let $f$ be the triangle edge opposite the input of $i$. Choose a
mark forcing $f$ before contraction. Every compatible matching of
the contracted graph lifts to a compatible matching. The lift
uses $f$ exactly when it uses the input of $i$. Hence the mark
requires $i$.

If the mark lay above the track, $L_i$ would keep it and omit all
three triangle edges. So the mark lies below the track. An arrow
giving $R_i$ would keep the mark and use only the output of $j$
at $A$ (Lemma~\ref{lem:arrow}). The unique completion would then
omit $f$, a contradiction.

Likewise a mark forcing the triangle edge opposite the output of $j$
must lie above its track, by $R_j$. Both constructions of a left
change at an arrow head use the two inputs and remove the rung
(Lemmas~\ref{lem:arrow} and~\ref{lem:extra}). An arrow giving $L_j$
would therefore keep the mark but use only the input of $i$ at $A$.
Again the forced edge would be absent.
Finally, if the other side vertex represented a triangle, using its
three attachments would give $R_i$ with just the rung at $A$. This
would also keep the mark forcing $f$ and omit $f$.
\end{proof}

\subsection{From arrows to track starts}

\noindent Fix a component after deleting the closed links. Let $s,X,T$ count
its switches, side triangles and tracks. In its directed forest
let $\mathcal R$ be the set of switches with no incoming arrow,
called \emph{real roots}, and let $v$ count the auxiliary roots.
For a switch $G$, let $d^+(G)$ be its outdegree and $\tau(G)$ be
one if it has a side triangle and zero otherwise.

\begin{lemma}\label{lem:forest}
In each component,
\begin{equation}\label{eq:forest}
 s+X\le 2T+3v+\sum_{G\in\mathcal R}\bigl(1+3d^+(G)+\tau(G)\bigr).
\end{equation}
Each summand is at most seven, and at most two if $G$ sends no arrow.
\end{lemma}

\begin{proof}
Let $m=v+\sum_{G\in\mathcal R}d^+(G)$ count the arrows leaving roots of
either kind. Every nonroot switch receives exactly one arrow.
Counting these arrows by their tails gives
\[
 s+X=m+\sum_{G\in\mathcal R}(1+\tau(G))
       +\sum_{G\text{ a nonroot switch}}\bigl(d^+(G)+\tau(G)\bigr).
\]
We split the last sum according to whether an arrow leaves the
switch on the same track as the incoming arrow. We bound the two
parts by $2T$ and $2m$, respectively.

\smallhead{Switches that continue along the incoming track}
Suppose a switch receives and sends an arrow at the same position.
At its other position the incoming arrow gives a left change and
the outgoing arrow gives a right change (Lemmas~\ref{lem:arrow}
and~\ref{lem:extra}). Each track has at most one position with
both changes by Lemma~\ref{lem:order}. Thus there are at most $T$
such switches.

None has a side triangle. In the notation of Lemma~\ref{lem:triangle},
an arrow entering at $i$ would give $L_j$, and an arrow leaving
at $j$ would give $R_i$. Both are forbidden. Each switch therefore
contributes at most two, for a total of at most $2T$.

\smallhead{Switches that do not continue}
A switch contributes to the second part only if it sends an
arrow or has a side triangle. It has at most one of each, so it
contributes at most two. In both cases there is a right change
at the incoming position. An outgoing arrow gives this change
because it uses the other position. If there is a triangle, the
incoming position must be $j$, and the triangle gives $R_j$.

Trace the incoming arrow backwards. At each nonroot switch we
reach, the incoming arrow must use the same track. Otherwise it
would give a left change before the right change at our starting
switch. Lemma~\ref{lem:order} rules this out. We thus reach one
of the $m$ arrows leaving roots.

No two starting switches lead to the same arrow. To see this,
follow the arrow forwards on its track. Each position sends at
most one arrow along the track. The first switch that does not
continue is the one we started from. Hence at most $m$ switches
contribute, each at most two.

Substitution of $m$ gives~\eqref{eq:forest}. A real root sends at most
two arrows. If it has a triangle, it sends at most one, since an arrow
on $j$ would give $R_i$. This proves the two bounds on the summands.
\end{proof}

In the example of Figure~\ref{fig:three}, the arrows form the
path $G_1\to G_2\to G_3$. The first arrow is on track $2$ and the
second on track $3$. Thus $G_2$ does not continue on the incoming
track. Its contribution $d^+(G_2)=1$ counts $G_3$ and is assigned to
the root arrow $G_1\to G_2$. The leaf $G_3$ contributes zero.

\subsection{From tracks to child ports}\label{sec:allocate}

\noindent In~\eqref{eq:forest} each track start accounts for two units.
Divide each real root's summand among the tracks it starts. If
there are two, each start costs at most $2+7/2=11/2$. If there
is only one, it costs at most $2+7=9$ and comes from a bipartite
special piece by Section~\ref{sec:tracks}.

At the head of an auxiliary arrow the new start takes the three
units for its auxiliary root, giving five in all. A start at the
head of an ordinary arrow costs just two. Any side triangle there
has already been counted in Lemma~\ref{lem:forest}.

Allow $11/2$ per boundary start. For an internal start at $G$,
allow $\lambda_G=9$ if $G$ is bipartite and $\lambda_G=11/2$
otherwise. Let $I$ be the sum of the internal allowances in the
component and let $t$ be its top degree.

\begin{lemma}\label{lem:component}
In each component,
\[
                     s+X\le \tfrac{11}{2}t-5+I .
\]
In particular, if $t\le3$ and $I=0$, then $s+X\le11$.
\end{lemma}

\begin{proof}
Reserve $11/2$ for each of the $t$ boundary edges. At most one
track starts on each edge. Of the total $(11/2)t+I$, we show
that at least five units are unused.
If there is no switch this follows from $t\ge2$.

Otherwise choose a switch $G_1$ nearest the top of the component.
It has no predecessor, so it is a real root and starts two tracks.
Their combined allowance is at least eleven. After counting two
units for each start, at least seven are available for the root
summand $1+3d^+(G_1)+\tau(G_1)$.

Each arrow from $G_1$ has a head $G_2$ at which a new track starts.
Indeed, if both positions at $G_2$ had predecessors, the ordinary
arrow would come from the nearer one. The other would lie strictly
above $G_1$, contrary to our choice. The new start at $G_2$ uses just
two units, leaving at least $11/2-2=7/2$ unused. These heads are
distinct since each switch receives at most one arrow. Thus the
starts counted here are all distinct, and the total saving is at least
\[
 7-\bigl(1+3d^+(G_1)+\tau(G_1)\bigr)+\tfrac72d^+(G_1)
       =6-\tau(G_1)+\tfrac12d^+(G_1)\ge5 .
\]
The last assertion follows from $s+X\le23/2$ and integrality.
\end{proof}

\Needspace{7\baselineskip}
\subsection{Summing over the special pieces}

\noindent Each closed link pays for the boundary term of a new
component. Open links at special pieces pay for internal starts.
When $t=3$ the boundary term is $23/2$. We allow eleven at the
closed link and cover any shortfall at an open link.

Let $w$ be a retained child port of a special piece $G$ with top
$u$. Let $t_w=d_G(w)$ and let $\underline{G}$ be the underlying
simple graph of $G$. Assign to the link at $w$ the amount
\[
 A_G(w)=
 \begin{cases}
  11+6\pos{t_w-3} & \text{if the link is closed},\\
  9d_{G-u}(w)+2 & \text{if it is open and $\underline{G}=C_4$},\\
  \lambda_G d_{G-u}(w) & \text{otherwise}.
 \end{cases}
\]

\begin{lemma}\label{lem:links}
For every special piece $G$, summing over its retained child ports gives
\[
                 \sum_w A_G(w)\le11q_G+15p_G+7\pos{q_G-2}.
\]
\end{lemma}
\begin{proof}
In $G-u$ choose two edge incidences at each vertex, as allowed by
Lemma~\ref{lem:pieces}(i), except when $\underline{G}=C_4$. In that
case choose the incidences of a spanning path of length two.
Call the chosen incidences ordinary and the others excess. Count
an incidence only at its own vertex.

Allow eleven units per retained child port. At a closed link,
$d_{G-u}(w)\ge t_w-1$. At most two incidences at $w$ are ordinary,
so at least $\pos{t_w-3}$ are excess. Six units per excess incidence
therefore suffice beyond the initial eleven.

If $G$ is nonbipartite, the two ordinary incidences at an open
link cost eleven together. Each excess incidence costs at most
six, since $11/2\le6$. There are $2|E(G-u)|-2r_G=2p_G$ excess
incidences in all. This gives at most $11q_G+12p_G$.

Now let $G$ be bipartite, and let $Y$ be the part not containing
$u$. Every open child port $w$ lies in $Y$, since at least two
edges join $u$ to $w$. Thus only excess incidences on the $Y$ side
can cost nine instead of six.

If $\underline{G}=C_4$, each open child port is an end of the
chosen path. Its one ordinary incidence and the two extra units
in $A_G(w)$ cost eleven. Each of the $p_G$ edges of $G-u$ outside
the path has one end in $Y$, so their excess incidences cost at most
$(9+6)p_G$ in total.

Otherwise $|V(G)|\ge6$. There are $2p_G-2$ excess incidences in
$G-u$. Since $G$ has a perfect matching, $|Y|=(r_G+1)/2$.
Exactly
\[
            |E(G-u)|-2|Y|=(r_G-1+p_G)-(r_G+1)=p_G-2
\]
excess incidences are in $Y$. At an open link the two ordinary
incidences cost eighteen, seven more than the initial eleven.
Hence the total beyond $11q_G$ is at most
\[
 6(2p_G-2)+3(p_G-2)+7q_G
   =15p_G-18+7q_G\le15p_G+7\pos{q_G-2} .\qedhere
\]
\end{proof}

\begin{proof}[Proof of Proposition~\ref{prop:switchcost}]
Sum Lemma~\ref{lem:component} over the components. Each incidence
at an open child port supplies at most one internal start, so the
open links cover the internal allowances. Each component except
the root component is entered by a unique closed link. For $t\ge4$
this link suffices, since $(11/2)t-5\le11+6(t-3)$.

Suppose $t\le3$. If $I=0$, eleven units suffice by
Lemma~\ref{lem:component}. If $I>0$, the first special piece $G$
in the component must have an open child link. Otherwise the
component would end at $G$ with no internal start. Any switches
above $G$ preserve the top degree $t$. At least two edges join
the top $u$ to one child port, so $u$ has at most two distinct
neighbours. Lemma~\ref{lem:pieces}(i) gives $\underline{G}=C_4$
and $t=3$. The two extra units on this open link cover the
shortfall of $23/2-11=1/2$. Different components use different links.

Only the root boundary term $(11/2)d-5$ remains outside the link
sums. Now apply Lemma~\ref{lem:links}, using
$\sum_{G\text{ special}}q_G=a-1$ from~\eqref{eq:sumq} and
$\sum_{G\text{ special}}p_G\le P$. This gives~\eqref{eq:switchcost}.
\end{proof}

\Needspace{8\baselineskip}
\section{Branches with no internal mark}\label{sec:branches}

\noindent Fix a branch with no internal mark, possibly the whole graph if
all marks meet the root vertex. Let $d$ be its top degree and $b'$
its number of nonbipartite pieces. By Lemma~\ref{lem:nomark}, the
top edges force all edges of the branch. Thus case~(b) admits no
left change and hence no arrow (Lemma~\ref{lem:order}). We can
count switches directly from the tracks they start.

\subsection{A bound in terms of the top degree}

\begin{lemma}\label{lem:branch}
A branch with no internal mark satisfies
\[
                         b'\le 1+\tfrac{11}{2}(d-3).
\]
\end{lemma}
\begin{proof}
If $d=3$, the branch is a single $K_4$ by Lemma~\ref{lem:nomark}.
Let $d\ge4$ and put $x=d-3$. As in case~(b), keep only pieces of
top degree at least four. All counts now refer to this tree. Every
$p_G$ is zero. Each branch we omit is a single $K_4$.

\smallhead{Special pieces and track starts}
Let $l$ count the leaves. Each leaf has $\ell_G=x_G\ge1$, and
each special unary piece has $\ell_G\ge1$. Since
$\sum_G\ell_G=x$ by~\eqref{eq:local}, we have $l\le x$ and at
most $x-l$ special unary pieces. There are at most $l-1$ branching
pieces. Thus $a\le l+(x-l)+(l-1)=x+l-1\le2x-1$.

Since $G-u$ is a cycle or a path of length two, each retained
child port has degree at most two in $G-u$ and at least four in
$G$. Thus at least two edges join it to $u$. All links are open,
so there is just one component. At most $d$ tracks start at the
top and at most two at each retained child port of a special
piece. By~\eqref{eq:sumq}, the number $T$ of tracks satisfies
\begin{equation}\label{eq:branchtracks}
                  T\le d+2(a-1)=x+1+2a .
\end{equation}

\smallhead{Where an omitted triangle can occur}
Suppose a nonbipartite piece $G$ has an omitted triangle at a
vertex $z$ of the odd cycle $G-u$. Since $z$ has degree three,
it has just one edge to $u$, its spoke. Let $f$ be the triangle
edge opposite the spoke. Choose a top edge forcing $f$. In any
compatible matching through this top edge the spoke must be used.

Keep the matching above $G$ and the spoke. Use the other two
attachments of the triangle as well. This covers the triangle
and the two neighbours of $z$ on the cycle. The remaining path
has even order and may be empty. Match it and complete the other
branches through the chosen edges. We have kept the top edge and
omitted $f$, a contradiction. Thus omitted triangles occur only
at bipartite pieces. In particular $X=0$.

\smallhead{Counting the switches}
Each switch starts one or two tracks. Let $s$ count all switches
and $n_1$ those that start just one track. Since there are no arrows,
the first input of each of these $n_1$ tracks comes from a bipartite
special piece.

At a bipartite piece the two multiplicities $m,n$ at the top
are at least two. The path $G-u$ has end degrees $m+1,n+1$
in $G$ and middle degree two. Hence
$\ell_G\ge m+n-3-(m-2)-(n-2)=1$.
The $l$ leaves use at least $l$ of the $x$ units in $\sum_G\ell_G$.
Thus at most $x-l$ nonleaf bipartite pieces supply starts, at most
one at each end of the path. It follows that $n_1\le2(x-l)$.
The other switches start two tracks each, so
$T=n_1+2(s-n_1)$ and $2s=T+n_1\le T+2(x-l)$.

Each nonbipartite special piece contributes one to $b'$ and has
no omitted children. At a bipartite piece the middle vertex of
$G-u$ has degree two, so it cannot be a child port. At most
$2-q_G$ triangles occur at the ends, exceeding one only at a leaf.
Including the $s$ switches and using~\eqref{eq:branchtracks} gives
\begin{equation}\label{eq:branchbound}
 b'\le a+l+s\le a+l+\tfrac12 T+x-l
     \le 2a+\tfrac32x+\tfrac12
     \le \tfrac{11}{2}x-\tfrac32 .\qedhere
\end{equation}
\end{proof}

\subsection{The case of four top edges}

\noindent For $d=4$ we need a sharper bound. In Section~\ref{sec:finish} the
parent may have $\ell_G=1$, leaving only $d-3=1$ beyond the one
piece already counted for this branch.

\begin{lemma}\label{lem:fourtop}
A branch with no internal mark and top degree four has $b'\le2$.
\end{lemma}
\begin{proof}
In the preceding proof $x=1$, so $1\le a\le2x-1=1$. The retained
tree consists of a chain of switches ending at the unique special
piece, a leaf. Each piece on this chain has top degree four. The leaf
is either a tetrahedron with one doubled edge at the top or a
four-cycle with both edges at the top doubled. In the first case
the odd cycle $G-u$ has length at most four, since every vertex
needs a spoke. In the second case both multiplicities are at least
two and sum to four.

The leaf supplies no starts, so all starts are at the top. Hence
$n_1=0$ and $2s=T\le4$. Both positions of every switch start
tracks. Thus no output can be the input of a later switch. All
inputs come from the top and all outputs go to the leaf. With two
switches the input pairs partition the four top edges. In a compatible
matching the
rung of a switch is used exactly when the selected top edge lies
outside its input pair.

There are no side triangles. Suppose $b'>2$. In each case we find
an edge $f$ that no top edge forces. It suffices to show that every
compatible matching through $f$ can be replaced by a perfect matching
with the same top edge but without $f$, since every top edge lies
in a compatible matching.

\noindent\emph{Tetrahedral leaf.}
The leaf has no omitted triangles, by the cycle
argument above. With two switches, at least one output pair would
enter distinct vertices $Y,Z$ of the leaf triangle, since the group
sizes are $2,1,1$. In every compatible matching containing $YZ$ that
pair's rung is present. Replace $YZ$ and the rung by the two outputs.
This preserves the top choice, so $YZ$ has no forcing top edge, a
contradiction. Thus $b'\le2$.

\noindent\emph{Four-cycle leaf.}
The four incoming edges enter the ends of a
path of length two in groups of two. Let $m$ be its middle vertex
and let $r$ be the number of ends expanded to triangles. Here
$b'=s+r$. Since $s,r\le2$, only two cases could give $b'>2$.

Suppose first that $r=2$ and $s\ge1$. In any compatible matching
using the rung of a fixed switch, keep the selected leaf input,
remove the rung and use both outputs of that switch. These are three
distinct inputs to the leaf, so one triangle receives two and the
other receives one. Rematch the leaf by joining $m$ to the free
vertex of the first triangle and pairing the remaining two vertices
of the second. The top edge is unchanged, so no top edge forces
the rung.

Suppose next that $r=1$ and $s=2$. If both outputs of a switch go
to the triangle, then whenever its rung is used the selected leaf
input goes to the unexpanded end. Keep this input and the edge
from $m$ to the triangle. Replace the rung and the internal triangle
edge by the two outputs. Again the rung is not forced.

Otherwise each switch sends one output to each end. Let $f$ be the
triangle edge opposite the first switch's output into the triangle.
In any compatible matching containing $f$, that output is used.
Hence the second rung is present and $m$ is matched to the unexpanded
end. Replace these two edges and $f$ by both outputs of the second
switch and the edge from $m$ to the triangle. This covers the six
exposed vertices and keeps the top choice, so $f$ is not forced.
This last contradiction proves $b'\le2$.
\end{proof}

\section{Completion of the upper bound}\label{sec:finish}

\noindent Return to the original tree. Let $d$ again be the degree of the
root vertex and put $h=k-2$. If all marks meet the root vertex,
then $P=0$ by Lemma~\ref{lem:nomark}. Since $3\le d\le k$,
Lemma~\ref{lem:branch} gives
$c(H)-1\le h+1+(11/2)(d-3)\le 74h$.

Otherwise use the tree retained in case~(a). We estimate the sum over
special pieces in~\eqref{eq:splitb}, then add the bound on $s+X$
from Proposition~\ref{prop:switchcost}. Since all omitted pieces
have $p_G=0$, put
\[
 L=\sum_{G\text{ retained}}\ell_G=d-3+2P\le 2h-2,\qquad
 \sigma=\sum_{G\text{ retained}}\pos{\ell_G-1}.
\]
Here $P\le h+2-d$ and $d\ge3$. Each positive $\ell_G$ contributes
one to $L-\sigma$, so this difference counts the pieces with $\ell_G>0$.

\smallhead{Special pieces}
Let $l$ count the leaves and $u_1$ the special unary pieces.
Each leaf contains both ends of a mark after contraction. They
remain distinct since no omitted child contains an internal mark.
Each special unary piece contains a marked endpoint or has
$\ell_G>0$. No endpoint is counted twice, so $2l+u_1\le2k+L-\sigma$.
Since $\sum_G(q_G-1)=-1$, the branching pieces contribute $l-1$.
Each contributes $1+\pos{q_G-2}$, so there are $l-1-Z$ of them.
Consequently
\begin{equation}\label{eq:a}
              a\le 2k+L-\sigma-1-Z\le4h+1-\sigma-Z .
\end{equation}

\smallhead{Omitted branches at special pieces}
Count one for each special piece $G$ and one for each omitted child.
Of the $r_G$ vertices below the top, $q_G$ are retained child ports,
leaving at most $r_G-q_G$ omitted children. Since $r_G$ is odd,
$r_G\le3+\ell_G$ gives $r_G\le3+2\pos{\ell_G-1}$. Thus by~\eqref{eq:sumq},
\[
              \sum_{G\text{ special}}(1+r_G-q_G)\le3a+1+2\sigma .
\]
For an omitted child $G'$ the additional contribution is $b(G')-1$.
It is zero for $x_{G'}=0$ by Lemma~\ref{lem:nomark}, at most one
for $x_{G'}=1$ by Lemma~\ref{lem:fourtop}, and at most $(11/2)x_{G'}$
for $x_{G'}\ge2$ by Lemma~\ref{lem:branch}. Summing over the omitted
children of special pieces gives
\[
 \sum_{G'} \bigl(b(G')-1\bigr)
 \le \sum_{G'} x_{G'}+\tfrac92\sum_{G'\,:\, x_{G'}\ge2}x_{G'}
 \le L+9\sigma .
\]
Indeed, the first sum of excesses is at most $L$ by~\eqref{eq:local}.
At any parent $G$ contributing to the second sum we have $\ell_G\ge2$,
so its children contribute at most $\ell_G\le2(\ell_G-1)$.

\smallhead{Total}
The sum over special pieces in~\eqref{eq:splitb} is at most
$3a+1+L+11\sigma$. To bound $s+X$ in~\eqref{eq:switchcost},
use~\eqref{eq:budget} and $d\ge3$ to get
\[
 \tfrac{11}{2}d-5+15P
 \le \tfrac{11}{2}d-5+15(h+2-d)\le15h-\tfrac72 .
\]
Combining these bounds with $D-1\le h$, $L\le2h-2$ and~\eqref{eq:a} gives
\begin{align*}
 c(H)-1&=D-1+b\\
 &\le h+3a+1+11\sigma+L+15h-\tfrac72+11(a-1)+7Z\\
 &\le 18h-\tfrac{31}{2}+14a+11\sigma+7Z\\
 &\le 18h-\tfrac{31}{2}+14(4h+1-\sigma-Z)+11\sigma+7Z\\
 &=74h-\tfrac32-3\sigma-7Z\le74h .
\end{align*}
Lemma~\ref{lem:split} with $\lambda=74$ now gives the upper bound
for all minimal graphs. Proposition~\ref{prop:lower} and the even
cycle for $k=2$ give the lower bound, proving Theorem~\ref{thm:main}.

\par
\begingroup
\small
\setlength{\parindent}{0pt}
\setlength{\parskip}{0pt}
\hyphenpenalty=10000
\interlinepenalty=10000
\newcommand{\declarationheading}[1]{%
  \par\addvspace{.85\baselineskip}%
  {\normalsize\bfseries #1\par}\nobreak
  \vspace{.18\baselineskip}\noindent\ignorespaces}

\declarationheading{Conflict of interest}
The authors declare that they have no conflict of interest.

\declarationheading{Data availability}
No datasets were generated or analysed during the current study.

\declarationheading{Declaration on the use of AI tools}
AI tools were used to explore proof strategies and possible improvements
to the bounds. AI tools assisted with manuscript preparation and review.
The authors take full responsibility for the mathematical content.
\par
\endgroup

\Needspace{19\baselineskip}
\end{document}